\documentclass[10pt,a4paper,reqno]{amsart}
\usepackage[cp1250]{inputenc}
\usepackage[english]{babel}
\usepackage{color}
\usepackage[colorlinks,linkcolor=blue,citecolor=red]{hyperref}
\usepackage{amssymb}
\usepackage{amsmath}
\usepackage{lmodern}
\usepackage[IL2]{fontenc}
\usepackage{url}
\usepackage{graphicx}
\usepackage{standalone}

\usepackage{pgf,tikz}
\usepackage{mathrsfs}
\usetikzlibrary{arrows}
\usetikzlibrary{snakes}
\usetikzlibrary{arrows}
\usetikzlibrary{calc}
\usetikzlibrary{patterns}
\usepackage{tkz-fct}

\newtheorem{defi}{\bf D\scriptsize EFINITION \normalsize}
\newtheorem{theorem}{\bf T\scriptsize HEOREM \normalsize}
\newtheorem{lm}{\bf L\scriptsize EMMA \normalsize}
\newtheorem{dk}{\bf C\scriptsize OROLLARY \normalsize}
\newtheorem{rem}{\bf R\scriptsize EMARK \normalsize}
\newtheorem{exa}{\bf E\scriptsize XAMPLE \normalsize}
\newtheorem{pro}{\bf P\scriptsize ROBLEM \normalsize}
\newtheorem{prop}{\bf P\scriptsize ROPOSITION \normalsize}
\newtheorem{no}{\bf N\scriptsize OTE \normalsize}

\def\kopr{\hfill\raisebox{3pt}{\framebox{$\star$}}}
\newenvironment{example}{\begin{exa}\rm}{$\kopr$\end{exa}}
\newenvironment{remark}{\begin{rem}\rm}{$\kopr$\end{rem}}
\newenvironment{definition}{\begin{defi}\rm}{\end{defi}}

\newenvironment{lemma}{\begin{lm}\it}{\end{lm}}
\newenvironment{corollary}{\begin{dk}\it}{\end{dk}}
\newenvironment{proposition}{\begin{prop}\it}{\end{prop}}

\newcommand{\nadsebou}[2]{\begin{array}{c} #1 \\ #2 \end{array}}

\newcommand{\zav}[1]{\left( #1 \right)}
\newcommand{\szav}[1]{\left\{ #1 \right\}}

\newcommand{\imag}{{\rm i}}

\newcommand{\abs}[1]{\left| #1 \right|}
\renewcommand\Re{\operatorname{Re}}
\renewcommand\Im{\operatorname{Im}}

\newcommand{\N}{\mathbb{N}}
\newcommand{\R}{{\mathbb{R}}}
\newcommand{\C}{{\mathbb{C}}}

\newcommand{\tr}{{\rm tr}\,}

\allowdisplaybreaks
\begin{document}
\title{Matrices with prescribed boundaries of their numerical ranges and sinusoidal spirals}
 \author{Petr Blaschke}
 \thanks{}
\address{ Mathematical Institute, Silesian University in Opava, Na Rybnicku 1, 746 01 Opava, Czech Republic}

\email{Petr.Blaschke@math.slu.cz}
\begin{abstract}
We investigate which sinusoidal spirals can occur as components
of Kippenhahn curves of finite matrices. We show that among
the curves $r^q=2\cos(q\varphi)$, this is possible precisely
for $q=1/n$, $n\in\N$, and provide explicit matrix
representations for these cases. We also derive formulas
for the class of sinusoidal spirals and the degree of those
with negative rational indices. Our results extend to
a much wider family of curves.
\end{abstract}
\maketitle

\section{Introduction}

For a matrix $A\in\C^{n\times n}$ its numerical range is defined as
$$
W(A):=\szav{u^\star Au;\ u\in\C^n,\ u^\star u=1}.
$$
The numerical range is a compact convex subset of the complex plane.
A natural inverse question is to ask which compact convex sets can be
obtained as numerical ranges of finite matrices. This is the
\textit{attainment problem}. It was already raised by Kippenhahn
\cite{Kippenhahnorig,Kippenhahn}. Its modern treatment is closely related
to hyperbolic polynomials and linear matrix inequalities. Helton and
Vinnikov \cite{HeltonVinnikov} characterized planar sets admitting definite
linear matrix inequality representations, while Henrion \cite{Henrion}
studied the semidefinite geometry of numerical ranges. A general necessary
and sufficient criterion was then formulated by Helton and Spitkovsky
\cite{HeltonSpitkovsky}, in terms of rigid convexity of the polar set.
Thus, the attainment problem has a theoretical characterization, even
though its application to a particular family of curves can be difficult.

In this paper we approach the problem through the geometry of plane curves.
By Kippenhahn's theorem, $W(A)$ is the convex hull of an algebraic curve
$C(A)$ associated with $A$, called the \textit{Kippenhahn curve}; see
\cite{Kippenhahnorig,Kippenhahn,WuGau}. 

We therefore ask \textit{which plane curves occur as algebraic components of
Kippenhahn curves}.

Rather than addressing this problem in full generality,
we concentrate on a particular family of plane curves
called \textit{sinusoidal spirals}. In polar coordinates they are given by
\begin{equation}\label{sinspiralintro}
r^q=2\cos\zav{q\varphi},
\qquad q\in\R\setminus\szav{0}.
\end{equation}
This family includes several familiar curves, such as the circle,
cardioid, lemniscate of Bernoulli, and many others. Sinusoidal spirals
were already studied by Colin Maclaurin in the eighteenth century; for
accounts of this classical family and its special cases see, e.g.,
\cite{Lawrence,Yates,Lockwood,MacTutorSinusoidal}. More recently,
their connection with Chebyshev polynomials and curvature has been
investigated in \cite{GielisSpirals}. Sinusoidal spirals have a
remarkably simple algebraic and geometric structure. In particular,
they behave well under several classical transformations of plane
curves.

The main question we address is the following: \textit{Which sinusoidal
spirals are components of a Kippenhahn curve of a finite matrix?}
The answer is particularly simple.

\begin{theorem}\label{mainclassification}
Let $q\in\R\setminus\szav{0}$, and let $\sigma_q$ denote the
sinusoidal spiral given by \eqref{sinspiralintro}. There exists a
finite complex matrix $A$ such that
$$
\sigma_q\subset C(A)
$$
if and only if
$$
q=\frac1n,\qquad n\in\N.
$$
\end{theorem}

The cardioid case $q=\frac12$ was already considered in
\cite[Example~4.19]{Blaschkecoval}, where we indicated that the same
method should apply to a wider family of sinusoidal spirals. The present
article develops this observation and gives a classification for the
whole family. Our approach is based on the coval description of plane
curves developed in \cite{Blaschkecoval}, which we briefly summarize here.

The results of this paper are, however, not restricted to sinusoidal
spirals. In fact, we consider a considerably wider family of curves
which can be described geometrically using the \textit{orthotomic
transformation}. Recall that the orthotomic of a plane curve with
respect to the origin is the locus of reflections of the origin in
the tangent lines of the curve. Equivalently, it is the envelope of
the family of circles whose centers lie on the original curve and
which pass through the origin.

We shall consider curves whose orthotomics are given in polar
coordinates by
$$
r^m=f\zav{e^{\imag m\varphi/n},
          e^{-\imag m\varphi/n}},
$$
where $m,n$ are positive integers and $f$ is a conjugate-symmetric
homogeneous polynomial of degree $n$. We show that for $m=1$
all such curves are Kippenhahn curves of explicitly constructed
matrices. For $m>1$, we obtain a necessary condition which,
together with irreducibility, excludes these curves from being
components of Kippenhahn curves.

Sinusoidal spirals form a subfamily of these more
general curves and are themselves invariant under
the orthotomic transformation.

The paper is organized as follows. In Section~\ref{sec:spirals}
we recall some geometric properties of sinusoidal spirals and
derive formulas for degree and class for a subfamily. In
Section~\ref{sec:ovalcoval} we introduce coval representations
and illustrate them on several examples. In
Section~\ref{sec:kippenhahn} we prove
Theorem~\ref{mainclassification}. Finally, in
Section~\ref{sec:construction} we establish the general
Toeplitz construction and discuss its geometric interpretation
in terms of the orthotomic transformation.

\section{Sinusoidal spirals}\label{sec:spirals}
\begin{definition}
Let $q\in\R\setminus\szav{0}$. The $q$-th \textit{sinusoidal spiral}
$\sigma_q$ is the curve given in polar coordinates by
\begin{equation}\label{sinspiralpolar}
r^q=2\cos\zav{q\varphi}.
\end{equation}
\end{definition}

This family contains many
classical curves. For instance, $\sigma_{-1}$ is a line, $\sigma_1$ is a
circle, $\sigma_{\frac12}$ is a cardioid, and $\sigma_2$ is the
lemniscate of Bernoulli. Further examples include the rectangular
hyperbola ($q=-2$), parabola ($q=-\frac12$), Kiepert curve ($q=3$),
Cayley sextic ($q=\frac13$), and Tschirnhausen cubic ($q=-\frac13$).
See \cite{Lawrence,Yates,Lockwood} for more examples and their classical
geometry.

\begin{figure}[ht]
\centering
\includegraphics[width=\textwidth]{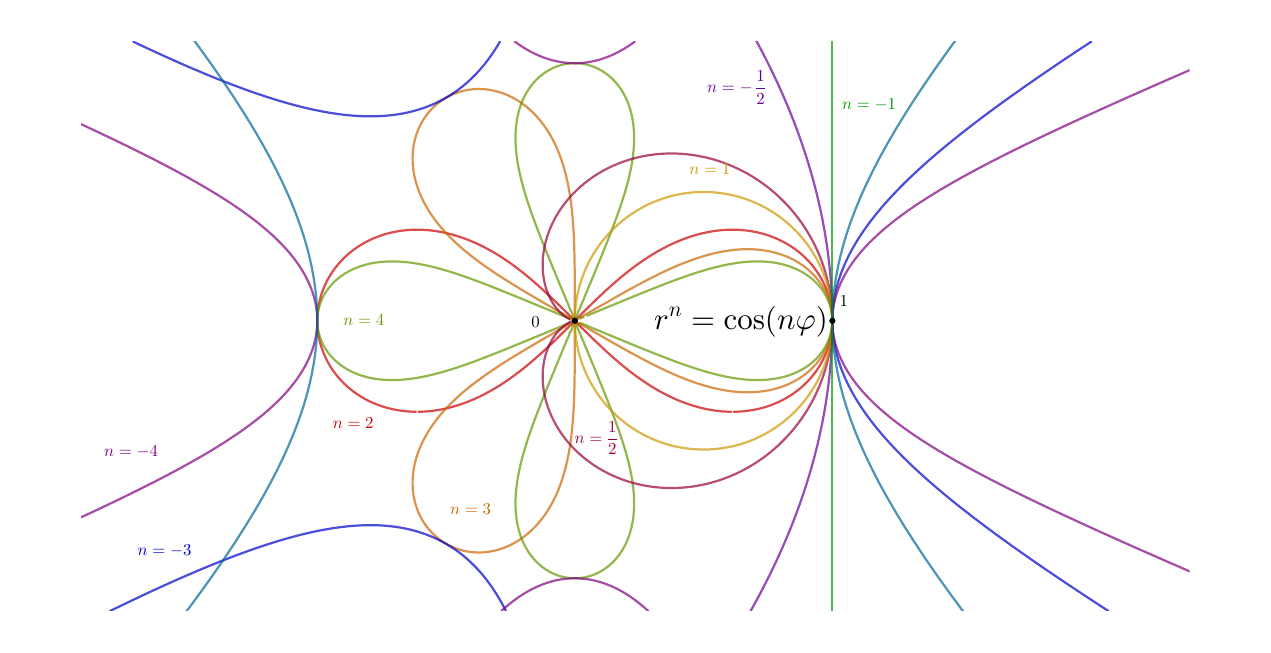}
\caption{A gallery of sinusoidal spirals. The curves shown here are
normalized by $r^q=\cos(q\varphi)$, rather than
\eqref{sinspiralpolar}; thus, for each $q$, they differ from $\sigma_q$
by the scaling factor $2^{-1/q}$.}
\label{fig:sinspiralfamily}
\end{figure}

The shape of a sinusoidal spiral depends considerably on the parameter
$q$. For $q>0$ the curve is bounded, since \eqref{sinspiralpolar} implies
$r\leq 2^{1/q}$, whereas for $q<0$ the curve has unbounded branches
approaching directions in which $\cos(q\varphi)=0$. The spiral is algebraic if and only if $q$ is rational
(see \cite{FerreolSinusoidal}; cf. also \cite{Lawrence,Yates}). Since every Kippenhahn curve is bounded and algebraic, we shall mainly consider positive rational values of $q$.

\begin{figure}[ht]
\centering
\includegraphics[width=\textwidth]{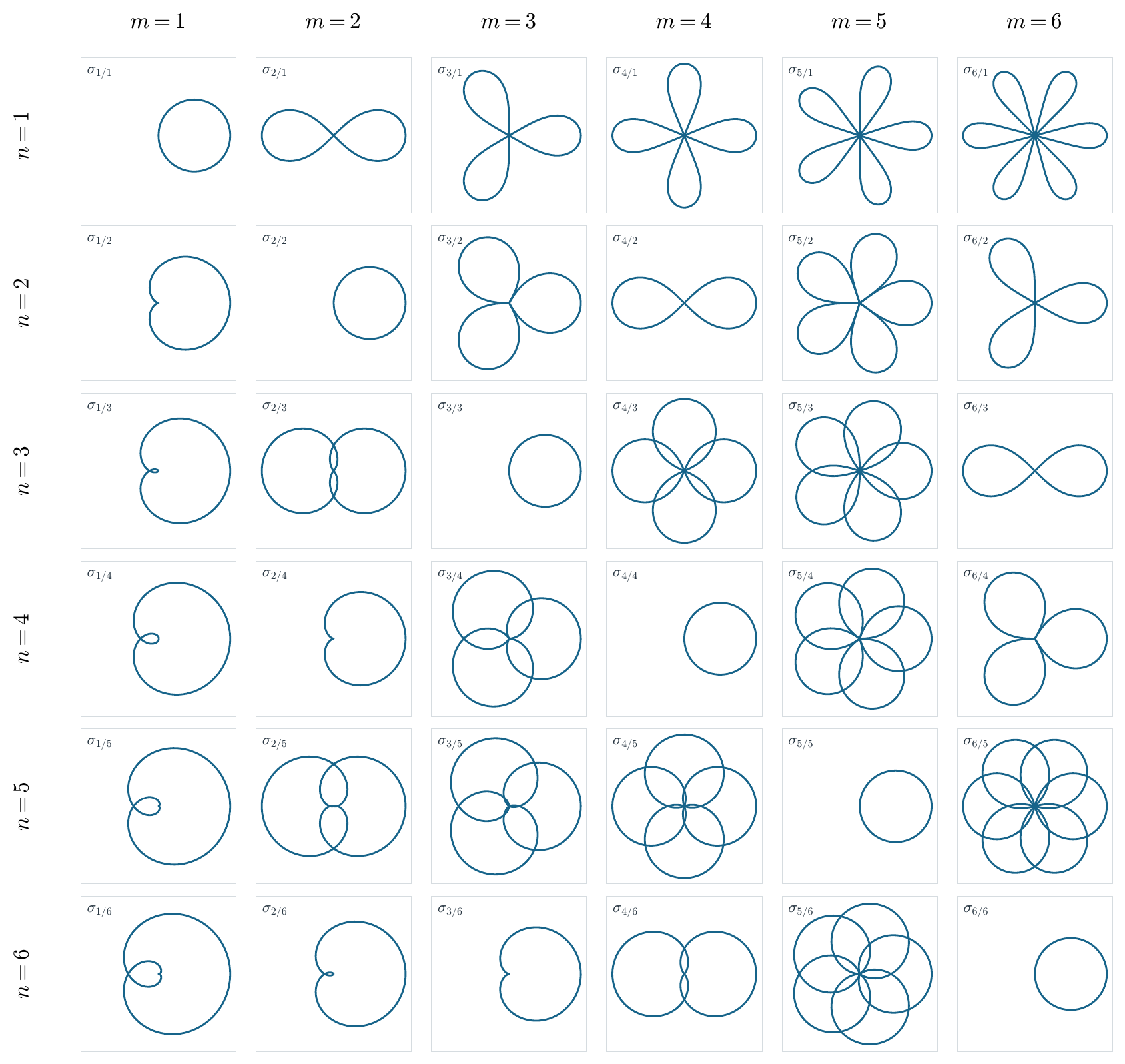}
\caption{Sinusoidal spirals $\sigma_{m/n}$ for
$1\leq m,n\leq 6$, normalized to unit maximum radius.}
\label{fig:sinspiraltable}
\end{figure}

Writing $q=\frac{m}{n}$ in lowest terms, with $m,n\in\mathbb{N}$, also gives information about the shape of the spiral. Roughly speaking, the numerator $m$ determines the number of ``petals''; see Figure~\ref{fig:sinspiraltable}.

Thus Theorem~\ref{mainclassification} says that a sinusoidal spiral occurring as a component of a Kippenhahn curve must have a single petal.

\subsection{Degree}
Sinusoidal spirals have been studied extensively for
centuries now, and their properties are discussed
in numerous classical works; see, for example,
\cite{Haton1876,Loria1902}. Although the algebraicity
of sinusoidal spirals with rational indices is well
known, an explicit formula for their algebraic degree
in full generality appears to be surprisingly
difficult to locate in the literature. The degrees
of certain special families are known, including
spirals with positive integer indices and those
with negative reciprocal indices; see, for example,
\cite{SanchezReyes2021} for the latter.
Given the long history of the subject, we suspect
that the general formula for the degree is already known and may
be buried in the classical literature. 

Using the results established below, we obtain the degree formula for sinusoidal spirals with negative rational indices.

\begin{proposition}\label{degreeProp}
Let $q=-\frac{m}{n}$ with $m,n\in\N$ coprime. Then the sinusoidal spiral $\sigma_{q}$ is an algebraic curve of degree $mn$. Its irreducible algebraic equation is given by
\begin{align}
\det\zav{I-z^m A_n^\star-{\bar z}^m A_n}=0,\qquad z:=x+\imag y,
\end{align} 
where $A_n=(I+J_n)^n$ and $J_n$ is the nilpotent Jordan block with ones on the superdiagonal.
\end{proposition}
The proof will be given in Section~\ref{sec:ovalcoval}.

\section{Coval representation}\label{sec:ovalcoval}
\subsection{Copolar coordinates}
We begin by introducing coordinates dual to polar coordinates:
\textit{copolar coordinates} $(p,\theta)$. Consider a regular plane curve
$z(s)=x(s)+\imag y(s)$ parametrized by its arc-length so that
$$
x'=\cos\theta,\qquad y'=\sin\theta.
$$
The angle $\theta$ is the \textit{tangential angle} and
$$
p:=xy'-yx'=x\sin\theta-y\cos\theta
$$
is the \textit{pedal coordinate} -- the signed distance from the origin to the tangent line (depending on the orientation). 
We shall seldom use the tangential angle $\theta$ explicitly. Instead, we use
\begin{align}\label{alphadef}
\alpha:=\frac{e^{\imag \theta}}{2\imag}.
\end{align}
The pair $(p,\theta)$ or $(p,\alpha)$ describes a tangent line rather than a point, and is in this sense dual to the usual polar coordinates $(r,\varphi)$.

In fact, for any curve in polar coordinates
$
f(r,\varphi)=0,
$ 
the copolar equation of its projective
dual is obtained by the substitution
$$
r=\frac1p,\qquad
\varphi=\theta-\frac{\pi}{2}.
$$
In short
\begin{align}\label{dualtransform}
f(r,\varphi)=0 \qquad \stackrel{D}{\longleftrightarrow} \qquad
f\zav{\frac{1}{p},\theta-\frac{\pi}{2}}=0.
\end{align}
The transformation $D$ is an involution. 

The family of sinusoidal spirals is invariant under duality up to a scaling factor. To accommodate the normalization in (\ref{sinspiralpolar}), we define $S_t$ as the change of scale acting on polar equations by
\begin{align}\label{scalingtransform}
f(r,\varphi)=0 \qquad \stackrel{S_t}{\longrightarrow} \qquad
f\zav{t r,\varphi}=0.
\end{align}
Thus $S_t$ scales the geometric curve by the factor $1/t$.

\begin{lemma}\label{sinspiralduallemma}
For any $q\notin\szav{0,-1}$, we have
$$
\sigma_q\ \stackrel{S_2D}{\longrightarrow}\
\sigma_{-\frac{q}{q+1}}.
$$
\end{lemma}
\begin{proof}
It is a classical property of sinusoidal spirals
that their dual curves are again sinusoidal spirals
(see \cite{FerreolPolar}). 
\end{proof}
In copolar coordinates we have the following.
\begin{lemma}\label{copolarsinspirallemma}
Consider a pair of non-zero real numbers $q,q'$, with $q\ne-1$, linked together by the following equality
\begin{equation}
\frac{1}{q'}-\frac{1}{q}=1.
\end{equation}
Then the $q$-th sinusoidal spiral $\sigma_{q}$
also satisfies, on a branch with $p>0$,
\begin{equation}\label{sinspiralcopolar}
p^{q'}=2^{1-q'}\cos\zav{q'\zav{\theta-\frac{\pi}{2}}},
\qquad \text{or}\qquad
p^{q'}=\alpha^{q'}+{\bar\alpha}^{q'}.
\end{equation}
\end{lemma}
\begin{remark}
One has 
\begin{equation}
q=\frac{q'}{1-q'},\qquad q'=\frac{q}{1+q}.
\end{equation}
In this article, it is usually more convenient to use the parameter $q'$ instead of $q$. We therefore introduce the notation
\begin{align}
\sigma^{q'}:=\sigma_q.
\end{align}
\end{remark}

\begin{proof}
The scaled dual of $\sigma_q$ is by Lemma~\ref{sinspiralduallemma}
$\sigma_{-q'}$. Therefore it satisfies
$$
r^{-q'}=2\cos(q'\varphi).
$$
To undo the scaled dual transformation, we first rescale using (\ref{scalingtransform}) and then apply (\ref{dualtransform}):
$$
r^{-q'}=2\cos(q'\varphi) \qquad \stackrel{S_{\frac12}}{\longleftrightarrow}\qquad 
\zav{\frac{r}{2}}^{-q'}=2\cos(q'\varphi)
\qquad \stackrel{D}{\longleftrightarrow}\qquad
(2p)^{q'}=2\cos\zav{q'\zav{\theta-\frac{\pi}{2}}}
$$
This is what we want.
\end{proof}
Recall that the \textit{class} of an algebraic curve is the degree of its dual curve (equivalently, the number of tangents through a generic point, counted with multiplicity).
\begin{lemma}\label{classnlemma}
Every plane algebraic curve $\gamma$ of class $n$ satisfies
\begin{align}
f(p,\alpha,\bar\alpha)=0,
\end{align}
for some homogeneous polynomial $f$ of total degree $n$.
\end{lemma}
\begin{proof}
The dual curve of $\gamma$ denoted by $\gamma^\star$ is, by definition of class, a degree $n$ algebraic curve, i.e. there exists a polynomial $g$ of degree $n$ such that every point on $\gamma^\star$ satisfies $g(x,y)=0$. 

We express $g$ in homogeneous coordinates as follows:
$$
f(t,z,\bar z)=t^n g\zav{\frac{2x}{t},\frac{2y}{t}},\qquad z:=x+\imag y.
$$
Therefore $\gamma^\star$ is given by
$$
f\zav{1,\frac{z}{2},\frac{\bar z}{2}}=0,
$$
By (\ref{dualtransform}), the original curve $\gamma$ satisfies
$$
f\zav{1,\frac{e^{\imag\theta}}{2p\imag},-\frac{e^{-\imag\theta}}{2p\imag}}=0,
$$
or
$$
f\zav{p,\alpha,\bar \alpha}=0,
$$
which is what we want.
\end{proof}

\begin{proposition}\label{sinspiralclass}
Let $m,n\in\mathbb{N}$ be coprime with $m\ne n$. The sinusoidal spiral $\sigma^{\frac{m}{n}}$ is an algebraic curve of class $mn$.
\end{proposition}

\begin{proof}
Recall that the copolar equation of $\sigma^{q'}$ is
$$
p^{\frac mn}=\alpha^{\frac mn}+{\bar\alpha}^{\frac mn}.
$$
Consequently,
\begin{equation}\label{classcopolar}
p^m=\zav{\alpha^{\frac mn}+{\bar \alpha}^{\frac mn}}^n.
\end{equation}

Let $z_0$ be a generic point in the complex
plane. A tangent line passes through $z_0$
if and only if
$p(z_0)=0$, i.e.
$$
p=\alpha\bar z_0+\bar\alpha z_0,
$$
for some $\alpha$.
Substituting into \eqref{classcopolar}, we
obtain

\begin{equation}\label{classtangents}
\zav{z_0+\bar z_0s^n}^m
       -\zav{1+s^m}^n=0,\qquad s:=\zav{{\alpha}/{\bar\alpha}}^\frac1n.
\end{equation}
This polynomial has degree $mn$ provided
$\bar z_0^m\ne1$.

To count distinct tangent lines, observe
that the complexified tangent line determined
by $s$ has the equation
$$
z+s^n\bar z=z_0+s^n\bar z_0.
$$
Thus distinct roots of \eqref{classtangents}
determine distinct tangent lines precisely
when their $n$-th powers are distinct.

So we need to show that for at least one value of $z_0,\bar z_0$ even in the complexification of the plane (i.e. treating $z_0,\bar z_0$ as independent complex numbers) there are precisely $mn$ different values of $s^n$ where $s$ are roots of (\ref{classtangents}).

We choose $\bar z_0=0$ and $z_0^m=2^{-n}e^{2\pi\imag\sqrt{2}}$. The equality (\ref{classtangents}) become
$$
2^{-n}e^{2\pi\imag\sqrt{2}}=(1+s^m)^n,
$$
with roots
$$
s_{k,l}:=\zav{\frac12 e^{\frac{2\pi\imag (k+\sqrt{2})}{n}}-1}^{\frac1m}e^{\frac{2\pi\imag l}{m}},\qquad \nadsebou{k=0,\dots,n-1}{l=0,\dots,m-1}.
$$
Therefore
$$
s^n_{k,l}=\zav{\frac12 e^{\frac{2\pi\imag (k+\sqrt{2})}{n}}-1}^{\frac nm}e^{\frac{2\pi\imag nl}{m}}.
$$
All these values are different. Indeed, note that
\begin{align*}
\abs{s_{k,l}^n}=\abs{\frac12 e^{\frac{2\pi\imag (k+\sqrt{2})}{n}}-1}^{\frac{n}{m}}
=\zav{\frac54-\cos\frac{2\pi (k+\sqrt{2})}{n}}^{\frac{n}{2m}},
\end{align*}
and the real values $\frac54-\cos\frac{2\pi (k+\sqrt{2})}{n}$ are all different. So different $k$ implies that $s_{k,l}^n$ sits on different level. Different $l$ in turn implies different phase of $s_{k,l}^n$ since $m,n$ are coprime.

Thus, indeed, we have $mn$ different (complex) tangents running through a (complex) point.  This is maximal number of tangents since (\ref{classtangents}) is of degree $mn$.

The class of $\sigma^{m/n}$ is therefore exactly $mn$. 

\end{proof}

\begin{proposition}\label{sigmadetreprprop}
Let $J_n$ denote the nilpotent Jordan block of size $n$ with ones on the superdiagonal.
Denote
\begin{align}\label{Adef}
A_n:=\zav{I+J_{n}}^{n}=\zav{\begin{array}{ccccc}
1 & n & \zav{\nadsebou{n}{2}} & \dots & \zav{\nadsebou{n}{n-1}} \\
0 & 1 & n & \dots & \zav{\nadsebou{n}{n-2}} \\
\vdots & \vdots & \vdots & \ddots & 1
\end{array}}.
\end{align}
Then the sinusoidal spiral $\sigma^{\frac{m}{n}}$ for $m,n\in\N$, $m\ne n$, satisfies
\begin{align}\label{sigmadetrepr}
F_{m,n}(p,\alpha,\bar\alpha):=\det\zav{p^mI_n-\alpha^m A_{n}^\star-{\bar \alpha}^m A_{n} }=0.
\end{align}
Moreover, the polynomial $F_{m,n}$ is irreducible for coprime $m,n$.
\end{proposition}
This is a consequence of a more general theorem which we will prove in Section~\ref{sec:construction}.

\subsection{Degree proof}
We can now prove Proposition~\ref{degreeProp}.
\begin{proof}
First suppose that $m=n=1$. Then $q=-1$,
and the polar equation
$$
r^{-1}=2\cos\varphi
$$
reduces to $x=\frac12$. Thus $\sigma_{-1}$
is a line and has degree one.

Now suppose that $m\ne n$. By Proposition~\ref{sinspiralclass} the class of $\sigma^{\frac{m}{n}}$ is $mn$. The same number is therefore also the degree of its dual curve which is $\sigma_{-\frac{m}{n}}$ by Lemma~\ref{sinspiralduallemma}.

The determinantal representation follows from applying the scaled dual transform $S_2D$ to $F_{m,n}$ (\ref{sigmadetrepr}). 
\end{proof}

\subsection{Coval representation}
We now recall the part of the coval theory from \cite{Blaschkecoval}
that we need. 

For any planar curve $(x,y)$ parametrized by arc-length and any $a\in\C$, denote by
$$
p(a):=-(y-\Im a)x'+(x-\Re a)y'
$$
the signed distance from $a$ to the tangent line at $x+\imag y$.
Thus $p(0)=p$, and, in copolar coordinates,
\begin{equation}\label{pedalpoleshift}
p(a)=p-\alpha \bar a-\bar\alpha a.
\end{equation}
The point $a$ from which the distance is measured is called a ``pole''.

A \textit{coval} is then any (piecewise smooth) curve for which there exists finitely many poles $a_1,\dots a_m$ and a function $f$ such that 
$$
f(p(a_1),\dots,p(a_m))=0,
$$
for any tangent line. We will concentrate here on the case of polynomial $f$.

\subsection{Greedy expansion}
Any algebraic curve can be described as a coval. The following is a simplified account of the greedy algorithm from \cite{Blaschkecoval}; the precise formulation, including exceptional cases, is given there.
\begin{lemma}(Greedy algorithm)

Let $f(x,y,z)$ be a homogeneous polynomial of degree $n$ which is
\begin{enumerate}
\item \textit{monic}, i.e. $f(1,0,0)=1$, and
\item \textit{conjugate symmetric}, i.e.
\begin{align}
\overline{f(x,y,z)}=f(\bar x,\bar z,\bar y),
\qquad \forall x,y,z.
\end{align}
\end{enumerate}
Denote the roots of $f(x,0,1)$ by $\xi_j$, repeated
with multiplicity. Then, generically, it holds
\begin{align}\label{greedystep}
f(p,\alpha,\bar\alpha)=\prod_{j=1}^n p(\xi_j)
- t_1(f)\alpha\bar\alpha\tilde f(p,\alpha,\bar\alpha),
\end{align}
where $t_1(f)\in\mathbb R$ and $\tilde f(x,y,z)$
is monic, conjugate symmetric, and homogeneous of degree
$n-2$. 
\end{lemma}
\begin{remark}
The general procedure, including
vanishing leading coefficients and poles at infinity,
is described in \cite{Blaschkecoval}. See Example~\ref{deltoidEx} for illustration.
\end{remark}
Successive iteration of (\ref{greedystep}) (if possible) gives us
\begin{align}\label{fexpansion}
f(p,\alpha,\bar\alpha)=\prod_{j=1}^{n}p\zav{\xi^{(1)}_j}-t_1(f)\alpha\bar\alpha\prod_{j=1}^{n-2}p\zav{\xi_j^{(2)}}+t_2(f)(\alpha\bar\alpha)^2\prod_{j=1}^{n-4}p\zav{\xi_j^{(3)}}+\dots
\end{align}
The complex numbers $\xi^{(1)}_j$ are called \textit{primary poles}, $\xi^{(2)}_j$ \textit{secondary poles} and so on. The number of poles decreases by two at each subsequent step. This is the \textit{greedy expansion}.
\subsection{Coval description of a Kippenhahn curve}

To describe a Kippenhahn curve, amazingly, one can use the natural matrix analogue of a pedal coordinate $p(a)$:
For a matrix $A\in\C^{n\times n}$ put
\begin{equation}\label{pedalmatrixagain}
p(A):=pI-\alpha A^\star-\bar\alpha A.
\end{equation}
As shown in \cite[Proposition~4.2]{Blaschkecoval}, the Kippenhahn curve $C(A)$ (and also the boundary curve of $W(A)$) satisfies
\begin{equation}\label{kippenhahnbycoval}
\det\zav{p(A)}=0.
\end{equation}
Note that $\det\zav{p(A)}$ is a monic, conjugate symmetric and homogeneous polynomial of degree $n$.

The main result of \cite[Theorem~4.12]{Blaschkecoval} gives us its greedy expansion.
\begin{theorem}\label{greedycovalexpansion}
Let $A\in\C^{n\times n}$, $n\geq 2$, and let
$\lambda_1,\dots,\lambda_n$ denote its eigenvalues, counted with
multiplicity. Then
\begin{equation}\label{greedyexpansion}
\det\zav{p(A)}=
\prod_{j=1}^n p(\lambda_j)
-\frac{t_1(A)}{4}\prod_{j=1}^{n-2}p(\sigma_j)
+\dots
\end{equation}
\end{theorem}
We can see that the primary poles are precisely the eigenvalues of $A$.
The numbers $\sigma_1,\dots,\sigma_{n-2}$
are the \textit{secondary values} of $A$.
For non-normal $A$, these are the roots of a polynomial of degree
$n-2$ associated with $A$; their precise definition and the construction
of the subsequent terms in (\ref{greedyexpansion}) are given in \cite{Blaschkecoval}. For normal matrices the expansion reduces to its first term.

The real number
\begin{equation}\label{nonormalitymeasure}
t_1(A):=\tr\zav{AA^\star}-\sum_{j=1}^n|\lambda_j|^2\geq 0,
\end{equation}
is always nonnegative. In fact, $t_1(A)$ measures the deviation of $A$ from normality, since $t_1(A)=0$ if and only if $A$ is normal.

This simple sign restriction will allow us to show that almost all sinusoidal spirals $\sigma_q$ (excepting $q=1/m$) cannot be Kippenhahn curves.
\subsection{Examples}
To illustrate the procedure, we compute the greedy expansions of several curves.
\begin{example}
The case $q=1$ 
$$
r=2\cos \varphi,
$$
corresponds to the circle
$$
(x-1)^2+y^2=1.
$$ 
For the coval representation we have $q'=1/2$, hence $m=1$, $n=2$. Proposition~\ref{sigmadetreprprop} shows that $\sigma_1=\sigma^{\frac{1}{2}}$ is the Kippenhahn curve of the matrix
$$
A_2=(I+J_2)^2=\zav{\nadsebou{1}{0}\nadsebou{2}{1}}.
$$
Thus $\det\zav{p(A_2)}=0$. Here the coval representation can be computed directly, without the greedy expansion:
\begin{align*}
\det(p(A_2))&=\det\zav{p\zav{\nadsebou{1}{0}\nadsebou{0}{1}}-\alpha \zav{\nadsebou{1}{2}\nadsebou{0}{1}} -\bar \alpha \zav{\nadsebou{1}{0}\nadsebou{2}{1}}}
=\det\zav{\nadsebou{p(1)}{-2\alpha}\nadsebou{-2\bar\alpha}{p(1)}}\\
&=p(1)^2-4\alpha\bar\alpha=p(1)^2-1=(p(1)-1)(p(1)+1).
\end{align*}
The equation $p(1)=1$ describes the same circle, since the signed distance from its center to a tangent is constant. The equation $p(1)=-1$ describes that circle with the opposite orientation.
\end{example}
\begin{example}
For $q=-2$ we get 
$$
r^{-2}=2\cos\zav{2\varphi}.
$$
This is the rectangular hyperbola 
$$
x^2-y^2=\frac12.
$$
The corresponding parameter is $q'=2$, so that $m=2$ and $n=1$. The formula (\ref{sigmadetrepr}) gives us
$$
F_{2,1}(p,\alpha,\bar\alpha)=\det\zav{p^2I-\alpha^2A_1^\star-{\bar\alpha}^2 A_1}=p^2-\alpha^2-{\bar\alpha}^2=0.
$$
The primary poles are roots of 
$$
F_{2,1}(x,0,1)=x^2-1^2,
$$
i.e. $1,-1$. Subtracting the primary term gives
$$
F_{2,1}(p,\alpha,\bar\alpha)-p(1)p(-1)=2\alpha\bar\alpha=\frac12,
$$
and the algorithm terminates here.
The greedy expansion is thus in the form
$$
\det\zav{p^2I-\alpha^2A_1^\star-{\bar\alpha}^2 A_1}=p(1)p(-1)+\frac12.
$$
Notice that this would be a greedy expansion of a matrix (\ref{greedyexpansion}) with $1,-1$ as eigenvalues but the factor $t_1(A)=-2$ is negative which is impossible. Another piece of evidence that a hyperbola cannot be a Kippenhahn curve, besides the fact that it is unbounded.

If we flip the sign of $t_1(A)$ we obtain
$$
p(1)p(-1)-\frac12=0,
$$ 
a formula for an ellipse (see \cite{Blaschkecoval}), which is well known to be the numerical range of a $2\times2$ matrix. 
\end{example}
\begin{example}\label{Berlemniscateexample}
The lemniscate of Bernoulli is a sinusoidal spiral $\sigma_2=\sigma^{\frac23}$ given in polar coordinates by
$$
r^2=2\cos(2\varphi).
$$
Its shape resembles the symbol $\infty$. We shall compute its coval equation.

By (\ref{sigmadetrepr}) we have
\begin{align*}
F_{2,3}(p,\alpha,\bar\alpha):=\det\zav{p^2I-\alpha^2 A_3^\star -{\bar \alpha}^2 A_3},\qquad A_3=\zav{
\begin{array}{ccc}
1 & 3 & 3 \\
0 & 1 & 3 \\
0 & 0 & 1
\end{array}}.
\end{align*}
The primary poles are solutions to
$$
F_{2,3}(x,0,1)=\det\zav{x^2I-A_3},
$$
i.e. square roots of the eigenvalues of $A_3$, so numbers $1,-1$ each with multiplicity 3.

Now we define
$$
\tilde f(p,\alpha,\bar\alpha):=\frac{F_{2,3}(p,\alpha,\bar\alpha)-p(1)^3p(-1)^3}{4\alpha\bar\alpha}.
$$ 
We have $\tilde f(1,0,0)=3/2$. After normalization we can repeat the procedure and obtain the greedy expansion
$$
F_{2,3}(p,\alpha,\bar\alpha)=p(1)^3p(-1)^3+\frac{3}{2}p(1)^2p(-1)^2
-\frac{15}{16}p\zav{\frac{2\imag}{\sqrt{5}}}p\zav{\frac{-2\imag}{\sqrt{5}}}-\frac58.
$$
Crucially $t_1(F_{2,3})=-6$ which is negative. Therefore the Bernoulli lemniscate is not itself a Kippenhahn curve. We shall see later that it cannot even be a component of the Kippenhahn curve of a larger matrix.
\end{example}

\begin{example}
For the cardioid $\sigma_{\frac12}=\sigma^{\frac13}$ we have 
\begin{align*}
F_{1,3}&=\det\zav{pI-\alpha A_3^\star -\bar\alpha A_3},
&A_3&=\zav{
\begin{array}{ccc}
1 & 3 & 3\\
0 & 1 & 3\\
0 & 0 & 1
\end{array}
}.
\end{align*}
The primary poles are eigenvalues of $A_3$, i.e. 1 with multiplicity 3 and one can easily compute the secondary pole to be at 0.
We end up with
$$
F_{1,3}=p(1)^3- \frac{27}{4} p(0),
$$
which is up to scaling the same as the coval equation for a cardioid from \cite{Blaschkecoval}. 
\end{example}

\begin{example}\label{deltoidEx}
Consider another example, the \textit{deltoid}:
$$
z=2e^{\imag t}+e^{-2\imag t}.
$$
This is a quartic curve with three cusps, resembling a curved triangle. Its dual curve satisfies
$$
g(x,y):=x^3+x^2-(3x-1)y^2=0,
$$
so the deltoid has class $3$.
By Lemma~\ref{classnlemma}, its copolar equation is obtained from
$$
f(p,\alpha,\bar \alpha):=p^3g\zav{\frac{\alpha+\bar \alpha}{p},\frac{\alpha-\bar \alpha}{\imag p}}=4\alpha^3+4{\bar \alpha}^3+4\alpha\bar \alpha p.
$$
Since $4\alpha\bar\alpha=1$, the deltoid satisfies
$$
p=-4\zav{\alpha^3+{\bar\alpha}^3}.
$$
This equation resembles the equation for $\sigma^3:$ $p^3=\alpha^3+{\bar\alpha}^3$ but with wrong exponent of $p$.

The simplified greedy expansion (\ref{greedystep}) does not apply directly, since
$$
f(x,0,1)=4,
$$
has degree zero rather than three; thus no finite primary poles are obtained.

The general algorithm in \cite{Blaschkecoval} allows to proceed even in the case when $f(x,0,1)$ is not of full degree but one has to allow the poles to be ``at infinity'' in the sense of projective space. 

With this extension, one can work out that all the primary poles of the deltoid, indeed, lie at infinity and the secondary pole is $0$. Specifically,
$$
f(p,\alpha,\bar \alpha)=4\prod_{\omega^3=-1}p(\infty \omega )+p(0),
$$
where 
$$
p(\infty z):=\lim_{t\to\infty}\frac{p(tz)}{t}=p(z)-p(0).
$$
This exceptional case is not needed in our main argument: by Theorem~\ref{greedycovalexpansion}, the primary and secondary poles of a nonnormal matrix are always finite.
\end{example}

\begin{lemma}\label{t1Alemma}
Let $n>0$, $m>1$ be integers. Let $A\in\mathbb{C}^{n\times n}$ with eigenvalues $\lambda_1,\dots,\lambda_n$. Denote
\begin{align}
F_A(x,y,z):=\det\zav{x^m I-y^m A^\star -z^m A}.
\end{align}
Then
\begin{align}
t_1(F_{A})=-m\sum_{j=1}^n|\lambda_j|^{\frac{2}{m}}.
\end{align}
\end{lemma}
\begin{proof}
The primary poles of $F_A$ are the $m$-th roots of the eigenvalues of $A$, each counted with multiplicity.
Therefore, by our construction
$$
t_1(F_A)=[\alpha\bar\alpha p^{mn-2}]\zav{\prod_{j=1}^n\prod_{\omega^m=1}p\zav{\lambda_j^{\frac1m}\omega}-F_A(p,\alpha,\bar\alpha)}.
$$

Since $m>1$ we have
$$
[\alpha\bar\alpha p^{mn-2}]F_A(p,\alpha,\bar\alpha)=0.
$$
Generally, it holds
$$
[\alpha\bar\alpha p^{k-2}]\prod_{j=1}^kp(a_j)=|\sum_{j=1}^ka_j|^2-\sum_{j=1}^k\abs{a_j}^2,
$$
Together with $\sum_{\omega^m=1}\omega=0$, this proves the formula, since each $m$-th root of $\lambda_j$ has squared modulus $|\lambda_j|^{2/m}$.
\end{proof}
\begin{corollary}\label{t1minusCor}
For $m>1,n>0$ (not necessarily coprime) it holds
\begin{align}
t_1(F_{m,n})=-mn<0.
\end{align}
\end{corollary}

\section{Proof of the main theorem}\label{sec:kippenhahn}
Assuming Proposition~\ref{sigmadetreprprop}, we have nearly everything needed to prove Theorem~\ref{mainclassification}. We first show that the sign restriction $t_1\geq0$ holds not only for Kippenhahn polynomials but also for their normalized conjugate-symmetric factors. This follows from the Helton--Vinnikov theorem \cite{HeltonVinnikov}.

\begin{lemma}\label{hyperbolicgreedylemma}
Suppose $A\in\mathbb{C}^{n\times n}$ is such that
$$
\det\zav{p(A)}=f(p,\alpha,\bar\alpha)g(p,\alpha,\bar\alpha),
$$
where $f$ is an irreducible, monic, homogeneous and conjugate symmetric polynomial of degree at least $2$. Then $t_1(f)\geq0$.
\end{lemma}
\begin{proof}
In real homogeneous coordinates the determinant $\det\zav{p(A)}$
is a hyperbolic polynomial. Every normalized real factor is also hyperbolic. By the Helton--Vinnikov theorem \cite{HeltonVinnikov}, $f$ admits a definite symmetric determinantal representation. Rewriting the resulting determinant in copolar coordinates yields $f=\det\zav{p(B)}$ for some complex matrix $B$. Theorem~\ref{greedycovalexpansion} then gives $t_1(f)=t_1(B)\geq0$.
\end{proof}
We now prove Theorem~\ref{mainclassification}.
\begin{proof}
The case $q'=\frac1n$ is realized because (\ref{sigmadetrepr}) with $m=1$ reduces to
$$
F_{1,n}=\det\zav{p(A_n)},
$$
and so by (\ref{kippenhahnbycoval}) we have $\sigma^{\frac1n}=C(A_n)$ or $\sigma_{\frac1n}=C(A_{n+1})$.
\bigskip

As noted above, the sinusoidal spiral $\sigma_q$ is not algebraic when $q$ is irrational and is unbounded when $q<0$. In neither case can it be a component of a Kippenhahn curve, which is bounded and algebraic.

For $q\in\mathbb Q_+$, write $q'=\frac{m}{n}$ in lowest terms, where $0<m<n$. The case $m=1$ has already been treated.
 
Hence suppose that $1<m<n$ and $\gcd(m,n)=1$.
Suppose that $\sigma^{\frac{m}{n}}$ is a component of $C(A)$ for some matrix $A$. Since $F_{m,n}$ is irreducible by Proposition~\ref{sigmadetreprprop} this would imply $F_{m,n}$ divides $\det(p(A))$. $F_{m,n}$ is also monic. By Lemma~\ref{hyperbolicgreedylemma} this means $t_1(F_{m,n})\geq 0$. But $t_1(F_{m,n})=-mn<0$ by Corollary~\ref{t1minusCor}. A contradiction.

Therefore  
$$
\sigma^{\frac{m}{n}}\not\subset C(A).
$$

\end{proof}

\section{Toeplitz matrix construction}\label{sec:construction}
Proposition~\ref{sigmadetreprprop} is a consequence of the following more general construction.

Remember that sinusoidal spiral $\sigma^{1/n}$ is given by
$$
p^{\frac{1}{n}}=\alpha^{\frac1n}+{\bar\alpha}^\frac1n.
$$
This can be written also as 
$$
p=f(\alpha^{1/n},{\bar \alpha}^{1/n}), \qquad f(u,v):=(u+v)^n.
$$
Note that $f$ is a homogeneous polynomial of degree $n$ and is \textit{conjugate palindromic} in the sense that its coefficients $f_k:=\zav{\nadsebou{n}{k}}$ satisfy $\overline{ f_k}=f_{n-k}$.

\begin{theorem}\label{palindromictoeplitz}
Let
$$
f(t)=\sum_{k=0}^n f_k t^k,\qquad \overline{f_k}=f_{n-k},
$$
be a conjugate palindromic polynomial of degree $n$. Put $A=f(J_n)$.
Then the curve given in copolar coordinates by
$$
p=f\zav{\alpha^{1/n},\bar\alpha^{1/n}},
\qquad \alpha=\frac{e^{\imag\theta}}{2\imag},
$$
where on the right-hand side $f$ denotes the
homogeneous polynomial
$$
f(u,v)=\sum_{k=0}^n f_k u^k v^{n-k},
$$
coincides with the Kippenhahn curve $C(A)$.
Here the quantity $\alpha^{1/n}$ is understood as
$$
\alpha^{\frac1n}:=2^{-\frac1n}e^{\imag \frac{\theta-\frac{\pi}{2}}{n}},
$$
and no particular branch of logarithm is assumed.

\end{theorem}

\begin{proof}
Observe that
$$
A=f(J_n)=
\zav{\begin{array}{cccccc}
f_0 & f_1 & f_2 & f_3 & \dots & f_{n-1}\\
0 & f_0 & f_1 & f_2 & \dots & f_{n-2}\\
0 & 0 & f_0 & f_1 & \dots & f_{n-3}\\
0 & 0 & 0 & f_0 & \dots & f_{n-4}\\
\vdots & \vdots & \vdots & \vdots & \ddots & \vdots\\
0 & 0 & 0 & 0 & \dots & f_0
\end{array}}.
$$
Therefore
$$
p(A)=
\zav{\begin{array}{cccccc}
p(f_0) & -\bar\alpha f_1 & -\bar\alpha f_2
& \dots & -\bar\alpha f_{n-1}\\
-\alpha\bar f_1 & p(f_0) & -\bar\alpha f_1
& \dots & -\bar\alpha f_{n-2}\\
-\alpha\bar f_2 & -\alpha\bar f_1 & p(f_0)
& \dots & -\bar\alpha f_{n-3}\\
\vdots & \vdots & \vdots & \ddots & \vdots\\
-\alpha\bar f_{n-1} & -\alpha\bar f_{n-2}
& -\alpha\bar f_{n-3} & \dots & p(f_0)
\end{array}}.
$$
Using $\bar f_k=f_{n-k}$, this becomes
$$
p(A)=
\zav{\begin{array}{cccccc}
p(f_0) & -\bar\alpha f_1 & -\bar\alpha f_2
& \dots & -\bar\alpha f_{n-1}\\
-\alpha f_{n-1} & p(f_0) & -\bar\alpha f_1
& \dots & -\bar\alpha f_{n-2}\\
-\alpha f_{n-2} & -\alpha f_{n-1} & p(f_0)
& \dots & -\bar\alpha f_{n-3}\\
\vdots & \vdots & \vdots & \ddots & \vdots\\
-\alpha f_1 & -\alpha f_2 & -\alpha f_3
& \dots & p(f_0)
\end{array}}.
$$

This matrix is almost circulant, except that
the factors $\alpha$ and $\bar\alpha$ do not
match. We can correct this by a unitary
transformation.

Put
$$
\omega:=(2\alpha)^{2/n}
=e^{\frac{2\imag\theta}{n}-\frac{\imag\pi}{n}}
$$
and consider the unitary diagonal matrix
$$
U=\operatorname{diag}
\zav{1,\omega,\omega^2,\dots,\omega^{n-1}}.
$$
Since
$$
\omega^n=\frac{\alpha}{\bar\alpha},
$$
we have
\begin{equation}\label{circulantidentity}
\bar\alpha\omega^k
=\alpha\bar\omega^{n-k}.
\end{equation}
Consequently, the matrix
$$
C:=U^\star p(A)U
$$
is circulant. Indeed, its first row is
$$
\zav{
p(f_0),-\bar\alpha\omega f_1,
-\bar\alpha\omega^2 f_2,\dots,
-\bar\alpha\omega^{n-1}f_{n-1}
},
$$
and its remaining rows are obtained by cyclic
shifts, as follows from
\eqref{circulantidentity}.

Recall that the determinant of a circulant
matrix is given by
$$
\det C=\prod_{k=0}^{n-1}
g\zav{e^{2\pi\imag k/n}},
$$
where $g$ is the polynomial whose coefficients
are the entries of the first row of $C$.
In our case,
\begin{align*}
g(t)
&=p(f_0)-\bar\alpha\omega t f_1
-\bar\alpha(\omega t)^2f_2
-\dots-\bar\alpha(\omega t)^{n-1}f_{n-1}\\
&=p-\bar\alpha f_0-\alpha\bar f_0
-\sum_{j=1}^{n-1}\bar\alpha(\omega t)^jf_j\\
&=p-\bar\alpha f_0-\bar\alpha\omega^nf_n
-\sum_{j=1}^{n-1}\bar\alpha(\omega t)^jf_j\\
&=p-\bar\alpha
\zav{f(\omega t)-\omega^n(t^n-1)f_n}.
\end{align*}
Hence, for every $k\in\mathbb Z$,
$$
g\zav{e^{2\pi\imag k/n}}
=p-\bar\alpha f\zav{\omega e^{2\pi\imag k/n}}.
$$
We obtain
\begin{equation}\label{copolarformula}
\det\zav{p(A)}
=
\prod_{k=0}^{n-1}
\zav{
p-\bar\alpha f\zav{
\omega e^{2\pi\imag k/n}
}
}.
\end{equation}

Let us now interpret this factorization
geometrically. Put
$$
p_k(\theta)=
\bar\alpha f\zav{\omega e^{2\pi\imag k/n}}.
$$
Since $\omega^n=\alpha/\bar\alpha$,
we can choose $u,v$ such that
$$
u^n=\alpha,\qquad v^n=\bar\alpha,
\qquad
\frac uv=\omega e^{2\pi\imag k/n}.
$$
By homogeneity,
$$
p_k(\theta)=f(u,v).
$$
Thus each factor of \eqref{copolarformula}
corresponds to
$$
p=f\zav{\alpha^{1/n},\bar\alpha^{1/n}},
$$
with a specific branch of logarithm chosen.

Moreover, the factors all describe the same
geometric curve. Indeed, since
$$
\alpha(\theta+\pi)=-\alpha(\theta),
\qquad
\omega(\theta+\pi)=
\omega(\theta)e^{2\pi\imag/n},
$$
we have
$$
p_k(\theta+\pi)=-p_{k+1}(\theta),
$$
where the indices are taken modulo $n$.
But the copolar coordinates
$$
(p,\theta)\quad\text{and}\quad
(-p,\theta+\pi)
$$
represent the same tangent line.
Consequently, all the factors in
\eqref{copolarformula} describe the same
curve, possibly with different orientations.

Therefore the curve
$$
p=f\zav{\alpha^{1/n},\bar\alpha^{1/n}}
$$
coincides with the Kippenhahn curve $C(A)$.
\end{proof}

\begin{corollary}\label{toeplitzdualpower}
Let $f$ and $A=f(J_n)$ be as in
Theorem~\ref{palindromictoeplitz}, and let
$m>1$ be an integer. Consider the curve
given in copolar coordinates by
\begin{align}\label{Toeplitzfamily}
p^m=f\zav{\alpha^{m/n},\bar\alpha^{m/n}}.
\end{align}
Its homogeneous copolar equation is
\begin{equation}\label{toeplitzpowerdet}
F_m(p,\alpha,\bar\alpha):=
\det\zav{p^mI-\alpha^m A^\star
                    -\bar\alpha^m A}=0.
\end{equation} 
If $F_m$ is irreducible, the
curve cannot be a component of the
Kippenhahn curve of any finite matrix.
\end{corollary}

\begin{proof}
The coval equation follows by applying Theorem~\ref{palindromictoeplitz} with $p$, $\alpha$, and $\bar\alpha$ replaced by $p^m$, $\alpha^m$, and $\bar\alpha^m$.

Since $A=f(J_n)$ is upper triangular, all its
eigenvalues equal $f(0)$. If $f(0)=0$, conjugate palindromicity gives $f_n=0$ as well, contradicting the assumption that $f$ has degree $n$. Thus $f(0)\ne0$, and Lemma~\ref{t1Alemma} gives
$$
t_1(F_m)=-mn\abs{f(0)}^{\frac{2}{m}}<0.
$$
Thus $F_m$ cannot represent the Kippenhahn curve of
a matrix.

If $F_m$ is irreducible, then by
Lemma~\ref{hyperbolicgreedylemma} it cannot
even be a factor of the coval equation of
another matrix. This proves the assertion.
\end{proof}

We are now in a position to prove Proposition~\ref{sigmadetreprprop}.
\begin{proof}
Proposition~\ref{sigmadetreprprop} now follows from Theorem~\ref{palindromictoeplitz} and Corollary~\ref{toeplitzdualpower} setting 
$$
f(x)=(1+x)^n,
$$
provided the polynomials $F_{m,n}$ are irreducible.
The homogeneous degree of $F_{m,n}$ is $mn$. By
Proposition~\ref{sinspiralclass}, the class of the spiral is also
$mn$. This means that the irreducible polynomial describing its
tangent lines already has degree $mn$. It divides $F_{m,n}$,
and hence coincides with it up to a constant. Therefore
$F_{m,n}$ is irreducible.
\end{proof}

\subsection{Orthotomic transformation}

The curves considered in Theorem~\ref{palindromictoeplitz} and Corollary~\ref{toeplitzdualpower} have
a simple geometric interpretation in terms of the
orthotomic transformation. 

\begin{figure}[ht]
\centering
\input{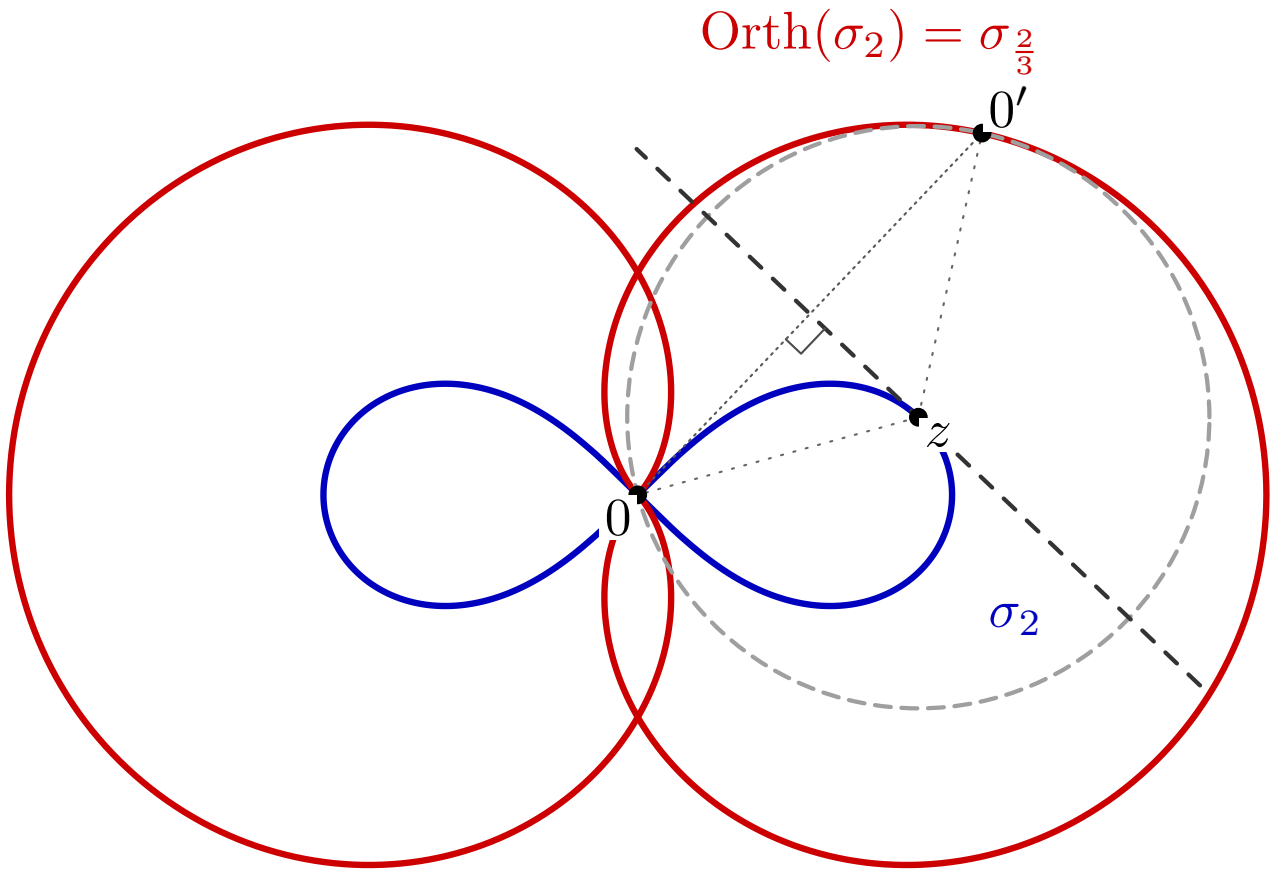}
\caption{Orthotomic transformation of the Bernoulli lemniscate. The resulting curve is the sinusoidal spiral $\sigma_{\frac23}$.}
\label{fig:orthotomic}
\end{figure}

Recall that the orthotomic
of a curve with respect to the origin is the locus
of reflections of the origin in the tangent lines
of the curve. Equivalently, it is the envelope of circles whose centres lie on the
original curve and which pass through the origin. See Figure~\ref{fig:orthotomic}.

In our copolar coordinates, the tangent line is
given by
$$
p=\alpha\bar z+\bar\alpha z,
\qquad
\alpha=\frac{e^{\imag\theta}}{2\imag}.
$$
The reflection of the origin in this line is
the point $z=4p\alpha$. Thus, in signed polar
coordinates, the orthotomic transformation is
given by
$$
r=2p,\qquad \varphi=\theta-\frac\pi2.
$$
Consequently, the orthotomic of the curve
$$
p^m=f\zav{\alpha^{m/n},\bar\alpha^{m/n}},
$$
where $f$ is a homogeneous polynomial of degree
$n$, has the polar equation
$$
r^m=f\zav{e^{\imag m\varphi/n},
           e^{-\imag m\varphi/n}}.
$$
In particular, for conjugate palindromic $f$,
the right-hand side is a real trigonometric
polynomial.

The family of sinusoidal spirals is invariant
under the orthotomic transformation. Indeed, the copolar relation (\ref{sinspiralcopolar}) gives
the orthotomic of $\sigma_q$ is
$\sigma_{q/(q+1)}$, provided $q\ne-1$.

\section{Cassini ovals}

The Bernoulli lemniscate $\sigma_2$ is a special case
of a family of curves known as Cassini ovals. These
are loci of points for which the product of the
distances from two fixed foci is constant.

To demonstrate that the methods developed in this
article are not limited to sinusoidal spirals
or to curves given by (\ref{Toeplitzfamily}),
we show that no Cassini oval of the form
\begin{equation}\label{Cassinioval}
|z||z-1|=\frac{C}{4},\qquad C>0,
\end{equation}
can be a component of the Kippenhahn curve of
any finite matrix.

Equation (\ref{Cassinioval}) shows that a Cassini
oval is an algebraic curve of degree four,
given in Cartesian coordinates by
$$
(x^2+y^2)((x-1)^2+y^2)=\frac{C^2}{16}.
$$
The case $C=1$ corresponds, up to a similarity,
to the Bernoulli lemniscate, which was already
considered in Example~\ref{Berlemniscateexample}.

For $C\ne1$, we can compute its dual curve
(the \textit{Cassini coval}) by standard methods.
The result is the following algebraic curve
of degree eight:
$$
g(x,y)=0,
$$
where
\begin{align*}
g(x,y)&=
C^{6} r^{8}+8 C^{4} r^{8}+16 C^{2} r^{8}
-256 r^{6}\\
&\quad
+\left(-16 y^{2}-128 x+256\right) C^{2} r^{6}\\
&\quad
+\left(-36 y^{2}-32 x+16\right) C^{4} r^{6}\\
&\quad
+\left(256 y^{2}+2560 x-10496\right) r^{4}\\
&\quad
+\left(96 x y^{2}+160 y^{2}
+256 x-1408\right) C^{2} r^{4}\\
&\quad
+\left(27 y^{4}+72 x y^{2}-56 y^{2}
+32 x-16\right) C^{4} r^{4}\\
&\quad
+\left(-2048 x y^{2}+14336 y^{2}
+22528 x-26624\right) r^{2}\\
&\quad
-384 y^{2}\left(y^{2}+6 x-13\right)
C^{2} r^{2}\\
&\quad
-4096 y^{4}-16384 x y^{2}
+24576 y^{2}+16384 x-4096\\
&\quad
+\left(1024 x y^{4}-3072 y^{4}
+1536 x^{3}-1536 x y^{2}
-512 x^{2}+512 y^{2}\right) C^{2}.
\end{align*}
Here $r^2=x^2+y^2$.

By Lemma~\ref{classnlemma}, the
homogeneous copolar equation of the Cassini
oval is therefore given by
$$
f(p,\alpha,\bar\alpha)
=-\frac{p^8}{4096}
g\zav{\frac{\alpha+\bar\alpha}{p},
       \frac{\alpha-\bar\alpha}{\imag p}}.
$$
The polynomial $f$ is homogeneous of degree
eight, conjugate symmetric, and monic in $p$.

We can now compute its greedy expansion
(\ref{fexpansion}). The result depends on
whether $C>1$ or $C<1$.

For $C>1$, we obtain
\begin{align*}
f(p,\alpha,\bar\alpha)
&=
\prod_{\scriptscriptstyle
z^3(z-1)^3(4z^2-4z+C^2)=0}
\hspace{-10mm} p(z)
+\frac{C^2+2}{8}
\prod_{\scriptscriptstyle
z^2(z-1)^2((4C^2+8)z(z-1)+3C^2)=0}
\hspace{-10mm} p(z)
+\dots.
\end{align*}
Consequently,
$$
t_1(f)=-\frac{C^2+2}{2}<0.
$$
For $0<C<1$, the expansion becomes
\begin{align*}
f(p,\alpha,\bar\alpha)
&=
\prod_{\scriptscriptstyle
z^3(z-1)^3(4z^2-4z+C^2)=0}
\hspace{-10mm} p(z)
+\frac{4-C^2}{8}
\prod_{\scriptscriptstyle
z^2(z-1)^2(4(C^2-4)z(z-1)-3C^2)=0}
\hspace{-10mm} p(z)
+\dots,
\end{align*}
and hence
$$
t_1(f)=-\frac{4-C^2}{2}<0.
$$
In both cases $t_1(f)<0$. 

It remains to show that $f$ is irreducible.
For $C\ne1$, the
Cassini oval is an irreducible quartic with
two ordinary double points at the circular
points at infinity. By Pl\"ucker's formula,
its class is
$$
4(4-1)-2\cdot2=8.
$$
See also \cite{LangerSinger2023} for the
class of Cassini ovals.

Since $f$ has degree eight and vanishes on
the dual of the Cassini oval, it must be
its irreducible defining polynomial, up to
a nonzero constant.

We conclude that \textit{no} Cassini oval for arbitrary $C>0$ can be an algebraic
component of the Kippenhahn curve of
a finite matrix.

\section*{Acknowledgment}
Research supported by GA\v{C}R grant no. 25-18042S and RVO funding for I\v{C}O 67985840.

\section*{AI Disclosure Statement}

During the preparation of this manuscript, the author used
ChatGPT (OpenAI) as an aid in organizing the manuscript,
and improving its exposition and LaTeX presentation.
All mathematical results and proofs are
the author's contribution, who takes full responsibility for the content
of the article.

\end{document}